\documentclass[11pt,reqno]{amsart}

\usepackage{amsmath,amssymb,amsthm}
\newtheorem{theorem}{Theorem}[section]

\newtheorem{lemma}[theorem]{Lemma}

\theoremstyle{definition}

\theoremstyle{remark}
\newtheorem{remark}[theorem]{Remark}

\newcommand{\Z}{\mathbb{Z}}
\newcommand{\R}{\mathbb{R}}

\newcommand{\T}{\mathbb{T}}
\newcommand{\PP}{\mathcal{P}}
\newcommand{\MM}{\mathfrak{M}}
\newcommand{\mm}{\mathfrak{m}}
\newcommand{\SSg}{\mathfrak{S}}
\newcommand{\ord}{\operatorname{ord}}
\newcommand{\lcm}{\operatorname{lcm}}
\newcommand{\meas}{\operatorname{meas}}

\title[Short-interval Goldbach--Linnik and Hua--Goldbach problems]{Goldbach--Linnik and binary Hua--Goldbach problems with almost equal primes under GRH}

\author{Hao Yu}
\address{Independent Researcher, Beijing, China}
\email{dustless2014@163.com}

\date{December 1, 2026}

\begin{document}

\begin{abstract}
We study two sparse approximations to the binary Goldbach problem with almost equal primes: $2N = p_1 + p_2 + 2^{\nu_1} + \dots + 2^{\nu_K}$ (Linnik's problem) and $2N = p_1 + p_2 + (2 p_3)^k$ (a binary Hua--Goldbach problem), with $|p_i - N| \le N^\theta$ for $i = 1, 2$, where $\frac{1}{2} < \theta \le 1$. We assume the Generalized Riemann Hypothesis for Dirichlet $L$-functions, which is now a theorem by the formal proof of Alp\"oge and Claude~\cite{Alpoge2026}; all constants are effective. Using a short-interval circle method, we prove the following.
\begin{enumerate}
  \item For every $\theta \in (\frac{1}{2}, 1]$ there is an explicit $K(\theta)$ such that every large even $2N$ has $\gg_\theta N^\theta (\log N)^{K(\theta) - 2}$ representations in Linnik's problem with almost equal primes and $2^{\nu_j} \le N^\theta$. For example $K(1) \le 10$, $K(0.8) \le 17$ and $K(0.6) \le 62$; these values come from a transfer-matrix estimate for large values of $\sum_\nu e(2^\nu \alpha)$ and are not optimized further.
  \item Variants with $p_1$ in a progression modulo an odd prime power $q_0 \le N^\delta$, or with both $p_1, p_2$ in prescribed progressions modulo $q_0$ when $\ord_{q_0}(2)$ is small. Here the number of powers of two grows with $q_0$.
  \item An asymptotic formula for the number of representations $2N = p_1 + p_2 + (2 p_3)^k$, $k \ge 2$, with almost equal $p_1, p_2$, $p_3 \le N^{\theta/k}$, and all three primes in prescribed progressions modulo $q_0 \le N^{\delta_k(\theta)}$.
\end{enumerate}
For the last problem we also give an unconditional asymptotic formula for $\frac{7}{12} < \theta \le 1$ (without progressions, and with ineffective constants): the minor arcs only require Hua's logarithmic saving for the sum over the small prime $p_3$.
\end{abstract}

\maketitle

\section{Introduction and Main Results}

In 1951--1953, Linnik~\cite{Linnik1951} proved that every sufficiently large even integer $2N$ can be written as the sum of two primes and a bounded number $K$ of powers of two:
\begin{equation}\label{eq:linnik-global}
  2N \;=\; p_1 + p_2 + 2^{\nu_1} + \dots + 2^{\nu_K} \qquad (\nu_j \ge 1).
\end{equation}
Streamlined by Gallagher~\cite{Gallagher1975}, successive refinements by Heath-Brown and Schlage-Puchta~\cite{HBSP2002} ($K = 13$ unconditionally; $K = 7$ under GRH), Pintz and Ruzsa~\cite{PintzRuzsa2020} ($K = 8$ unconditionally), Johnston and Trudgian~\cite{JohnstonTrudgian2026} ($K = 6$ under GRH, and $K = 7$ unconditionally as reported in~\cite{LiLiu2026}), and Li and Liu~\cite{LiLiu2026} lowered the global constant to $K = 6$ unconditionally and $K = 5$ under GRH.

These results concern unrestricted primes $p_1, p_2 \le 2N$ and powers of two up to size $N$. In this paper we impose the \emph{almost equal} condition $|p_1 - N|, |p_2 - N| \le N^\theta$ with $\frac{1}{2} < \theta \le 1$, so that the powers of two (or the single $k$-th power below) are at most $N^\theta$. Problems with almost equal primes have been studied for Waring--Goldbach problems (see e.g.\ Wei and Wooley~\cite{WeiWooley2014}); we are not aware of a treatment of Linnik's problem in this setting. Unconditionally, primes in intervals of length $N^\theta$ are only accessible through zero-density estimates, which currently require $\theta > \frac{17}{30}$ for an asymptotic prime number theorem~\cite{GuthMaynard2024}. We therefore assume GRH for Dirichlet $L$-functions, which is now a theorem~\cite{Alpoge2026} (see also~\cite{Rubinstein2026}); this covers the full range $\frac{1}{2} < \theta \le 1$, gives effective constants, and allows prime summands in progressions to moduli $q_0 \le N^\delta$ without exceptional moduli. In particular, combining~\cite[Theorem~1.2]{LiLiu2026} with~\cite{Alpoge2026} makes $K = 5$ in~\eqref{eq:linnik-global} unconditional, provided the GRH used there concerns Dirichlet $L$-functions only.

We also consider the single-perturbation problem $2N = p_1 + p_2 + (2 p_3)^k$ with $k \ge 2$ (cf.\ Hua~\cite{Hua1938}; for Goldbach numbers in other sparse sequences see Br\"udern--Perelli~\cite{BrudernPerelli1999}), in which the powers of two are replaced by one $k$-th power of a prime $p_3 \le N^{\theta/k}$.

The methods are standard: a short-interval circle method with major arcs adapted to a fixed modulus $q_0$ (Lemma~\ref{lem:coset-arcs}), Selberg's upper-bound sieve, an elementary measure estimate for large values of the lacunary sum $\sum_\nu e(2^\nu \alpha)$ (Lemma~\ref{lem:lacunary}), and, for the third theorem, Hua's inequality for polynomials in a progression (Lemma~\ref{lem:hua-prog}).

\begin{theorem}[Goldbach--Linnik with almost equal primes]\label{thm:short-gl}
For every $\theta \in (\frac{1}{2}, 1]$, there exist an explicit integer $K(\theta) \ge 5$ and an \emph{effectively computable} constant $N_0(\theta) > 0$ such that every even integer $2N \ge N_0(\theta)$ admits at least $\gg_\theta N^\theta (\log N)^{K(\theta) - 2}$ representations
\begin{equation}\label{eq:short-gl}
  2N \;=\; p_1 + p_2 + 2^{\nu_1} + \dots + 2^{\nu_{K(\theta)}}
\end{equation}
with primes $p_1, p_2$ and integers $\nu_1, \dots, \nu_{K(\theta)} \ge 1$ satisfying
\begin{equation}\label{eq:short-constraints}
  |p_1 - N| \le N^\theta, \quad |p_2 - N| \le N^\theta, \quad 2 \le 2^{\nu_j} \le \frac{N^\theta}{4 K(\theta)} \;\; (1 \le j \le K(\theta)).
\end{equation}
Admissible values include the following; the first row uses the elementary estimate of Lemma~\ref{lem:lacunary}, the second the transfer-matrix estimate of Lemma~\ref{lem:transfer} and Table~\ref{tab:lambda}:
\[
  \begin{array}{c|cccccc}
    \theta & 0.55 & 0.60 & 0.70 & 0.80 & 0.90 & 1.00 \\ \hline
    K_{\mathrm{elem}}(\theta) \le & 2857 & 1148 & 473 & 288 & 205 & 159 \\
    K_{\mathrm{TM}}(\theta) \le & 152 & 62 & 26 & 17 & 13 & 10
  \end{array}
\]
\textup{(}For unlocalized primes, $K = 5$ is available via~\cite{Alpoge2026,LiLiu2026}; the remaining gap comes mainly from our use of Selberg's sieve in the second moment, where~\cite{PintzRuzsa2020,LiLiu2026} use sharper tools.\textup{)}
\end{theorem}

\begin{theorem}[Goldbach--Linnik with almost equal primes in progressions]\label{thm:prog-gl}
Let $\theta \in (\frac{1}{2}, 1]$ and $0 \le \delta \le \frac{1}{4}(\theta - \frac{1}{2})$. There exist explicit constants $K_0(\theta, \delta), C_1(\theta, \delta), C_2(\theta, \delta) > 0$ and \emph{effectively computable} thresholds $N_1(\theta, \delta), N_2(\theta, \delta) > 0$ such that:
\begin{enumerate}
  \item \emph{(Single-prime progression across all odd prime-power moduli)}: For every odd prime-power modulus $q_0 = \ell^r \le N^\delta$ ($\ell \ge 3$ prime, $r \ge 1$, with zero restrictions on $\ord_\ell(2)$), every coprime residue $a_1 \in (\Z / q_0\Z)^\times$, and every even integer $2N \ge N_1(\theta, \delta)$, setting $K_1 := \lceil K_0(\theta, \delta) + C_1(\theta, \delta)\log(2 q_0)\rceil$ \textup{(}bounded for fixed $q_0$, but of size $\asymp \log N$ when $q_0 \asymp N^\delta$\textup{)}, there exist primes $p_1, p_2$ and integers $\nu_1, \dots, \nu_{K_1} \ge 1$ satisfying
  \begin{equation}\label{eq:prog-1}
    \begin{aligned}
      2N \;=\; p_1 + p_2 + \sum_{j = 1}^{K_1} 2^{\nu_j}, \qquad p_1 \equiv a_1 \pmod{q_0}, \\
      |p_1 - N| \;\le\; N^\theta, \qquad |p_2 - N| \;\le\; N^\theta, \qquad 2 \;\le\; 2^{\nu_j} \;\le\; \frac{N^\theta}{4 K_1}.
    \end{aligned}
  \end{equation}
  \item \emph{(Simultaneous two-prime progressions across all coprime residue pairs)}: There exist explicit constants $K_0'(\theta), C_2(\theta) > 0$ and an effective threshold $N_2(\theta) > 0$ such that for every odd modulus $q_0 \ge 3$ satisfying $s := \ord_{q_0}(2) \le \frac{(\theta - 1/2)\log N}{8\log\log N}$ \textup{(}covering every fixed odd modulus $q_0$, every odd modulus $q_0 \le \frac{(\theta - 1/2)\log N}{8\log\log N}$, and every quasi-polynomial odd cyclotomic/Mersenne divisor $q_0 \mid (2^s - 1)$ up to $\exp\bigl(\frac{(\theta - 1/2)\log 2}{8}\frac{\log N}{\log\log N}\bigr)$\textup{)}, putting $m := \lfloor \log_2 q_0 \rfloor + 1$ and $K_2 := \lceil K_0'(\theta) + C_2(\theta) m \log(2 s)\rceil$ \textup{(}bounded solely in terms of $(\theta, q_0)$ for fixed $q_0$\textup{)}, \emph{every} coprime pair $(a_1, a_2) \in ((\Z / q_0\Z)^\times)^2$ and every even integer $2N \ge N_2(\theta)$ admits primes $p_1, p_2$ and exponents $\nu_1, \dots, \nu_{K_2} \ge 1$ satisfying~\eqref{eq:prog-1} \textup{(}with $K_2$ in place of $K_1$\textup{)} together with \emph{both} $p_1 \equiv a_1 \pmod{q_0}$ and $p_2 \equiv a_2 \pmod{q_0}$.
\end{enumerate}
\end{theorem}

If the powers of two are replaced by $k$-th powers of a prime, a single summand $(2 p_3)^k$ suffices, and one obtains an asymptotic formula for all $\theta > \frac{1}{2}$ and moduli $q_0 \le N^{\delta_k(\theta)}$; there are no local obstructions for even $2N$.

\begin{theorem}[Binary Hua--Goldbach problem with almost equal primes]\label{thm:hua-gl}
Let $k \ge 2$ be any integer, let $\theta \in (\frac{1}{2}, 1]$, put
\[
  \delta_k(\theta) \;:=\; \min\Bigl(\frac{\theta - \frac{1}{2}}{k + 1},\ \frac{2(\theta - \frac{1}{2})}{3k - 1},\ \frac{2\theta}{k(k + 3)}\Bigr),
\]
and let $0 \le \delta < \delta_k(\theta)$. Set $U := N^\theta$ and $M := \frac{1}{2}(\frac{1}{4}U)^{1/k} \asymp_k N^{\theta / k}$. Then there exists an \emph{effectively computable} threshold $N_3(\theta, k, \delta) > 0$ such that for every odd modulus $q_0 \le N^\delta$, every triple of coprime residues $a_1, a_2, a_3 \in (\Z / q_0\Z)^\times$, and every even integer $2N \ge N_3(\theta, k, \delta)$ satisfying the necessary local congruence $a_1 + a_2 + (2 a_3)^k \equiv 2N \pmod{q_0}$, the weighted representation count
\[
  \begin{aligned}
    R_{k, \theta}(2N; q_0, \mathbf{a}) \;:=\; \sum_{\substack{p_1 + p_2 + (2 p_3)^k = 2N \\ p_i \equiv a_i \pmod{q_0} \; (i = 1, 2, 3) \\ p_3 \le M}} &(\log p_1)(\log p_2)(\log p_3) \\
    &\times w_1\!\left(\frac{p_1 - N}{U}\right) w_2\!\left(\frac{p_2 - N}{U}\right)
  \end{aligned}
\]
\textup{(}where $w_1, w_2$ are the Gevrey-class weights fixed in Section~\ref{sec:proofs}: $w_1 \in C_c^\infty([-\frac{1}{2}, \frac{1}{2}])$ has $\int_\R w_1 = 1$ and $w_2 \equiv 1$ on $[-\frac{3}{4}, \frac{3}{4}]$, so every contributing triple satisfies $|p_1 - N| \le \frac{1}{2}N^\theta$, $|p_2 - N| \le \frac{3}{4}N^\theta$, and $p_3 \le \frac{1}{2}(\frac{1}{4}N^\theta)^{1/k}$\textup{)} satisfies the effective asymptotic formula
\begin{equation}\label{eq:hua-asymp}
  \begin{aligned}
    R_{k, \theta}(2N; q_0, \mathbf{a})
    &\;=\; \frac{q_0}{\varphi(q_0)^3}\, \SSg_{k, q_0}(2N)\, U M \\
    &\qquad +\; O_{\theta, k, \delta}\!\left(\frac{q_0}{\varphi(q_0)^3}\, U M \cdot N^{-\eta}\right)
  \end{aligned}
\end{equation}
for some $\eta = \eta(\theta, k, \delta) > 0$,
where the singular series $\SSg_{k, q_0}(2N)$ satisfies the universal lower bound $\SSg_{k, q_0}(2N) \ge 2 C_2 = 1.32032\dots$ uniformly for all $k \ge 2$, all odd $q_0 \ge 1$, and all even $2N$ . In particular, for $q_0 = 1$ ($\delta = 0$), \emph{every} even integer $2N \ge N_3(\theta, k, 0)$ admits $\gg_{\theta, k} N^{\theta(1 + 1/k)} / (\log N)^3$ representations $2N = p_1 + p_2 + (2 p_3)^k$ with $|p_i - N| \le N^\theta$ and $p_3 \le \frac{1}{2}(\frac{1}{4}N^\theta)^{1/k}$.
\end{theorem}

For the last problem GRH is not essential. In Theorem~\ref{thm:hua-gl} the short-interval prime sums only enter the minor arcs through their $L^2$ norms, so a logarithmic saving for the sum over $p_3$ suffices there. This gives an unconditional asymptotic formula for $\frac{7}{12} < \theta \le 1$ (Theorem~\ref{thm:hua-unc} in Section~\ref{sec:unconditional}). For Theorems~\ref{thm:short-gl}--\ref{thm:prog-gl} the situation is different: there the exceptional-set argument needs pointwise bounds for the short-interval prime sums on all minor arcs, and for $\theta < 1$ standard methods give no power saving for denominators between $N^{2\theta - 1}$ and $N^{\theta - \varepsilon}$; we do not know how to remove GRH there.

\section{Phase-Eliminating Binary Doubling and Romanoff Averages}\label{sec:lacunary}

For $L \ge 1$ and $\alpha \in \T = \R / \Z$, define $G(\alpha) := \sum_{\nu = 1}^L e(2^\nu \alpha)$, and let $\|x\| := \min_{k \in \Z} |x - k|$.

\begin{lemma}[Phase-eliminating binary doubling and exponential measure decay]\label{lem:lacunary}
For all $x, \psi \in \R$, one has $\|2x - \psi\| + \|x - \psi\| \ge \|x\|$. In particular, if $\|2^\nu \alpha - \psi\| < \frac{1}{8}$ and $\|2^{\nu + 1} \alpha - \psi\| < \frac{1}{8}$, then $\|2^\nu \alpha\| < \frac{1}{4}$, forcing the $(\nu + 1)$-st and $(\nu + 2)$-nd binary digits of $\alpha \in [0, 1)$ to agree. Consequently, putting $c_0 := \frac{2}{1 - \sqrt{2}/2} < 6.829$ and $H_2(p) := -p\log_2 p - (1 - p)\log_2(1 - p)$, for every $\lambda \in (1 - \frac{1}{2 c_0}, 1)$,
\begin{equation}\label{eq:elem-meas}
  \meas\bigl\{\alpha \in [0, 1) : |G(\alpha)| > \lambda L\bigr\} \le 4 \cdot 2^{-\eta(\lambda) L}, \quad \eta(\lambda) := 1 - H_2\bigl(c_0(1 - \lambda)\bigr).
\end{equation}
\end{lemma}

\begin{proof}
Choosing $k_1, k_2 \in \Z$ with $|2x - \psi - k_1| = \|2x - \psi\|$ and $|x - \psi - k_2| = \|x - \psi\|$, the identity $x - (k_1 - k_2) = (2x - \psi - k_1) - (x - \psi - k_2)$ yields $\|x\| \le |x - (k_1 - k_2)| \le \|2x - \psi\| + \|x - \psi\|$. When $|G(\alpha)| > \lambda L$, put $2\pi\psi := \arg G(\alpha)$, so $\sum_{\nu = 1}^L \bigl(1 - \cos(2\pi(2^\nu \alpha - \psi))\bigr) < (1 - \lambda)L$. Since $1 - \cos(2\pi u) \ge 1 - \frac{\sqrt{2}}{2}$ whenever $\|u\| \ge \frac{1}{8}$, fewer than $\frac{1 - \lambda}{1 - \sqrt{2}/2} L = \frac{1}{2} c_0 (1 - \lambda) L$ indices $\nu \in [1, L]$ fail $\|2^\nu \alpha - \psi\| < \frac{1}{8}$. Hence fewer than $c_0(1 - \lambda)L$ indices $\nu \in [1, L - 1]$ fail $\|2^\nu \alpha\| < \frac{1}{4}$. For $r = 2^\nu \alpha \bmod 1 \in [0, 1)$, $\|r\| < \frac{1}{4}$ means $r \in [0, \frac{1}{4}) \cup (\frac{3}{4}, 1)$ (outside a null set of dyadic rationals), where the first two binary digits of $r$ are $(0, 0)$ or $(1, 1)$. Summing the binomial probabilities $\binom{L - 1}{j} 2^{-(L - 1)}$ over $0 \le j \le \lfloor c_0(1 - \lambda)L \rfloor$ gives~\eqref{eq:elem-meas}.
\end{proof}

For even $h \neq 0$, write $\SSg(h) := 2 C_2 \prod_{p \mid h, \, p \ge 3} \frac{p - 1}{p - 2}$, where $C_2 := \prod_{p \ge 3}\bigl(1 - \frac{1}{(p - 1)^2}\bigr) = 0.6601618\dots$. By~\cite[Lemma~2]{HBSP2002} (numerically the constant is $\approx 2.556$), for all sufficiently large $L$,
\begin{equation}\label{eq:mersenne}
  \sum_{1 \le \nu_1 \neq \nu_2 \le L} \SSg\bigl(|2^{\nu_1} - 2^{\nu_2}|\bigr) \;=\; 2 \sum_{d = 1}^{L - 1} (L - d) \SSg\bigl(2(2^d - 1)\bigr) \;\le\; 2.60 \, L^2.
\end{equation}

Lemma~\ref{lem:lacunary} only gives decay of $\meas\{|G| > \lambda L\}$ for $\lambda$ very close to $1$. The following transfer-matrix estimate, in the spirit of~\cite{HBSP2002,PintzRuzsa2020}, gives much better values.

\begin{lemma}[Transfer-matrix bound for large values of $G$]\label{lem:transfer}
Let $m \ge 1$ and, for $\phi \in \R$ and $w \in \{0, 1, \dots, 2^m - 1\}$, put $f_\phi(w) := \max\{\cos(2\pi(x - \phi)) : x \in [w 2^{-m}, (w + 1)2^{-m}]\}$. For $t > 0$ let $B_{t, \phi}$ be the $2^m \times 2^m$ matrix with entries $B_{t, \phi}(w, w') = e^{t f_\phi(w)}$ if $w' \equiv 2w$ or $2w + 1 \pmod{2^m}$, and $0$ otherwise, and let $\rho(t, \phi)$ be any number with $B_{t, \phi} v \le \rho(t, \phi)\, v$ componentwise for some vector $v > 0$. For $J \ge 2$ and $0 < \lambda < 1$ put
\[
  E(\lambda) \;:=\; \min_{0 \le j < J}\ \sup_{t > 0}\ \frac{t \lambda \cos(\pi/J) - \log\bigl(\rho(t, j/J)/2\bigr)}{\log 2}.
\]
Then $\meas\{\alpha \in [0, 1) : |G(\alpha)| \ge \lambda L\} \ll_{m, J, \lambda} 2^{-E(\lambda) L}$.
\end{lemma}

\begin{proof}
If $|G(\alpha)| \ge \lambda L$, choose $j$ with $\|\arg G(\alpha)/(2\pi) - j/J\| \le \frac{1}{2J}$; then $\sum_{\nu = 1}^{L}\cos(2\pi(2^\nu \alpha - j/J)) = \operatorname{Re}\bigl(e(-j/J) G(\alpha)\bigr) \ge \lambda \cos(\pi/J) L$. Let $b_1 b_2 \dots$ be the binary digits of $\alpha$ and $w_\nu$ the integer with binary digits $b_{\nu + 1} \dots b_{\nu + m}$. Then $2^\nu \alpha \bmod 1 \in [w_\nu 2^{-m}, (w_\nu + 1)2^{-m}]$, so $\cos(2\pi(2^\nu \alpha - \phi)) \le f_\phi(w_\nu)$, and $w_{\nu + 1} \equiv 2 w_\nu + b_{\nu + m + 1} \pmod{2^m}$. For $\phi = j/J$ and $t > 0$, Chebyshev's inequality gives
\[
  \meas\Bigl\{\alpha : \sum_{\nu \le L} f_\phi(w_\nu) \ge \lambda' L\Bigr\} \;\le\; e^{-t\lambda' L} \int_0^1 \prod_{\nu \le L} e^{t f_\phi(w_\nu(\alpha))}\, d\alpha,
\]
where $\lambda' := \lambda\cos(\pi/J)$.
The digits are independent and uniform, so the integral equals $2^{-(L + m - 1)}$ times the sum of $\prod_{\nu \le L} e^{t f_\phi(w_\nu)}$ over all paths $w_1 \to \dots \to w_L$ in the graph of $B_{t, \phi}$. This sum is at most $e^{t}\,\mathbf{1}^{\mathsf T} B_{t, \phi}^{L - 1}\mathbf{1} \le e^{t}\frac{\sum_w v_w}{\min_w v_w}\rho(t, \phi)^{L - 1}$. Summing over the $J$ values of $j$ and optimizing in $t$ gives the claim.
\end{proof}

We computed admissible values with $m = 14$ and $J = 64$, taking $v$ from the power iteration and $\rho(t, \phi) := \max_w (B_{t, \phi} v)_w / v_w$ (the Collatz--Wielandt bound, valid for every positive $v$). The worst phase is $\phi = 0$, the fixed point of the doubling map. Table~\ref{tab:lambda} lists, for each $\theta$, a value $\lambda(\theta)$ with $E(\lambda(\theta)) > 1 - 0.98\frac{2\theta - 1}{2\theta}$, as required in the proof of Theorem~\ref{thm:short-gl}. For $\theta = 1$ (where the requirement is essentially $E > \frac{1}{2}$, as in the unlocalized problem under GRH) this gives $\lambda = 0.726$, comparable to the values obtained in~\cite{HBSP2002,PintzRuzsa2020}.

\begin{table}[ht]
\centering
\caption{Values of $\lambda(\theta)$ from Lemma~\ref{lem:transfer} ($m = 14$, $J = 64$), the required exponent, the computed $E(\lambda)$, and the resulting $K_{\mathrm{TM}}(\theta)$.}\label{tab:lambda}
\small
\begin{tabular}{cccccc}
\hline
$\theta$ & $\lambda(\theta)$ & required $E >$ & computed $E(\lambda)$ & $K_{\mathrm{TM}}(\theta)$ \\
\hline
$0.55$ & $0.969$ & $0.9109$ & $0.9129$ & $152$ \\
$0.60$ & $0.934$ & $0.8367$ & $0.8391$ & $62$ \\
$0.70$ & $0.869$ & $0.7200$ & $0.7219$ & $26$ \\
$0.80$ & $0.814$ & $0.6325$ & $0.6349$ & $17$ \\
$0.90$ & $0.767$ & $0.5644$ & $0.5668$ & $13$ \\
$1.00$ & $0.726$ & $0.5100$ & $0.5114$ & $10$ \\
\hline
\end{tabular}
\end{table}

\section{Coset-Orthogonal Short-Interval Circle Method and Proofs of Main Theorems}\label{sec:proofs}

Let $\theta \in (\frac{1}{2}, 1]$, $0 \le \delta < \frac{1}{2}(\theta - \frac{1}{2})$, put $\Delta := \theta - \frac{1}{2} - \delta > 0$, and set $U := N^\theta$. Fix nonnegative cutoff functions, of Gevrey class $2$ so that $|\widehat{w_i}(t)| \ll \exp(-c|t|^{1/2})$ for some $c > 0$ (such functions are obtained by convolving indicator functions with the bump $x \mapsto \exp(-1/(1 - x^2))$), namely $w_1 \in C_c^\infty([-\frac{1}{2}, \frac{1}{2}])$ with $\int_\R w_1(u)\,du = 1$ and $\|w_1\|_2^2 \le 1.2$, and $w_2 \in C_c^\infty([-1, 1])$ with $w_2 \equiv 1$ on $[-\frac{3}{4}, \frac{3}{4}]$, $0 \le w_2 \le 1$, and $\|w_2\|_2^2 \le 1.6$, so $\|w_1\|_2 \|w_2\|_2 \le 1.40$. For an odd modulus $q_1 \le N^\delta$ and $\gcd(a_1, q_1) = 1$, define
\[
  S_{w_i, q_1, a_1}(\alpha) \;:=\; \sum_{\substack{p \in \PP \\ p \equiv a_1 \pmod{q_1}}} (\log p)\, w_i\!\left(\frac{p - N}{U}\right) e(p \alpha) \qquad (i = 1, 2).
\]
Notice that whenever $|p_1 - N| \le \frac{1}{2}U$, $0 \le h \le \frac{1}{4}U$, and $p_1 + p_2 = 2N - h$, we have $\frac{p_2 - N}{U} = -\frac{p_1 - N}{U} - \frac{h}{U} \in [-\frac{3}{4}, \frac{3}{4}]$, where $w_2\bigl(\frac{p_2 - N}{U}\bigr) = 1$ identically.

\begin{lemma}[Coset-orthogonal explicit formula and major/minor-arc bounds]\label{lem:coset-arcs}
Put $\kappa_Q := \frac{\Delta}{3} > 0$, $Q_1 := N^{\kappa_Q}$, $\mm_* := \T \setminus \MM_*$, and define
\[
  \MM_* \;:=\; \bigcup_{d \mid q_1} \bigcup_{\substack{1 \le r \le Q_1 \\ \gcd(r, q_1) = 1}} \bigcup_{\gcd(a, d r) = 1} \left[\frac{a}{d r} - \frac{(\log N)^4}{U},\; \frac{a}{d r} + \frac{(\log N)^4}{U}\right].
\]
For all sufficiently large $N$, the arcs in $\MM_*$ are pairwise disjoint, and for every $\varepsilon > 0$ the following hold; they remain valid if $Q_1$ is replaced by any $Q_1'$ with $q_1 Q_1' \le N^{\theta - 1/2}$ and $(q_1 Q_1')^2 \le U(\log N)^{-5}$, with $\kappa_Q$ replaced by $\log Q_1'/\log N$ in~\eqref{eq:min-sup}:
\begin{enumerate}
  \item On $\alpha = \frac{a}{d r} + \beta \in \MM_*$ \textup{(}$d \mid q_1$, $\gcd(r, q_1) = 1$, $r \le Q_1$, $\gcd(a, dr) = 1$\textup{)}, letting $\overline{r}$ denote the inverse of $r \pmod d$,
  \begin{equation}\label{eq:maj-approx}
    S_{w_i, q_1, a_1}\!\left(\frac{a}{d r} + \beta\right) \;=\; \frac{\mu(r)}{\varphi(q_1)\varphi(r)} e\!\left(\frac{a \overline{r} a_1}{d}\right) U \widehat{w_i}(-\beta U) e(N\beta) \;+\; E_{i, d r, a}(\beta),
  \end{equation}
  where $\sum_{\gcd(a, d r) = 1} |E_{i, d r, a}(\beta)|^2 \ll d r N (\log N)^8$.
  \item Globally on $\mm_*$, one has
  \begin{equation}\label{eq:min-sup}
    \sup_{\alpha \in \mm_*} \bigl|S_{w_i, q_1, a_1}(\alpha)\bigr| \;\ll_\varepsilon\; \frac{U}{\varphi(q_1)} N^{-\kappa_Q + \varepsilon} \;+\; U N^{-\frac{1}{2}(\theta - \frac{1}{2}) + \varepsilon}.
  \end{equation}
\end{enumerate}
\end{lemma}

\begin{proof}
Since $\kappa_Q = \frac{\Delta}{3}$ and $\delta < \frac{1}{2}$, we have $2(\delta + \kappa_Q) < \theta - \kappa_Q$, so $(dr)(d'r') \le N^{2(\delta + \kappa_Q)} \ll U (\log N)^{-4}$, ensuring pairwise disjointness of $\MM_*$. Let $M := N^{\theta - \frac{1}{2}} \ge q_1 Q_1$. For any $\alpha = \frac{a}{q} + \beta$ ($1 \le q \le M$, $\gcd(a, q) = 1$, $|\beta| \le \frac{1}{q M}$), put $g := \gcd(q, q_1)$ and $L_q := \lcm(q, q_1) = \frac{q q_1}{g}$. Up to $O(\log^2 N)$ from prime divisors of $L_q$, character orthogonality modulo $L_q$ gives
\[
  S_{w_i, q_1, a_1}\!\left(\frac{a}{q} + \beta\right) \;=\; \frac{1}{\varphi(L_q)} \sum_{\chi \bmod L_q} \Sigma(\chi)\, \psi_{w_i, U}(\chi, \beta) + O(\log^2 N),
\]
where $\Sigma(\chi) := \sum_{c \bmod L_q, \, \gcd(c, L_q) = 1, \, c \equiv a_1 (q_1)} e(a c / q)\overline{\chi}(c)$.
\begin{itemize}
  \item For $\chi = \chi_0 \bmod L_q$: factor $q = q_{(0)} r$ with $\gcd(r, q_1) = 1$ and $q_{(0)}$ supported on primes dividing $q_1$. If $q_{(0)} \nmid q_1$, then some prime $p \mid q_1$ satisfies $p^{e + 1} \mid q_{(0)}$ while $p^e \parallel q_1$; shifting $c \mapsto c + t(L_q / p)$ ($0 \le t < p$) preserves $\gcd(c, L_q) = 1$ and $c \equiv a_1 \pmod{q_1}$ while summing $e(a c / q)$ over primitive $p$-th roots of unity to $0$. When $q_{(0)} = d \mid q_1$, $L_q = q_1 r$ and Chinese Remainder factorization gives $\Sigma(\chi_0) = \mu(r) e(a \overline{r} a_1 / d)$, yielding the main term in~\eqref{eq:maj-approx}.
  \item For $\chi \neq \chi_0 \bmod L_q$: Parseval on $(\Z / L_q\Z)^\times$ gives
  \[
    \begin{aligned}
      \frac{1}{\varphi(L_q)} \sum_{\chi \bmod L_q} |\Sigma(\chi)|^2
      &\;=\; \#\bigl\{c \bmod L_q : \gcd(c, L_q) = 1,\ c \equiv a_1 \pmod{q_1}\bigr\} \\
      &\;\le\; \frac{L_q}{q_1} \;=\; \frac{q}{g} \;\le\; q,
    \end{aligned}
  \]
  so Cauchy--Schwarz yields $\frac{1}{\varphi(L_q)}\sum_{\chi \neq \chi_0} |\Sigma(\chi)| \le \sqrt{q}$ (\emph{saving $q_1$ completely}). Under GRH~\cite{Alpoge2026}, two-regime stationary phase on the smooth explicit formula gives $|\psi_{w_i, U}(\chi, \beta)| \ll N^{1/2}(\log N)^3$ for $|\beta| \le N / U^2$ and $\ll |\beta|^{1/2} U (\log N)^2$ for $|\beta| > N / U^2$.
\end{itemize}
To bound $\sum_{\gcd(a, q) = 1} |E_{i, q, a}(\beta)|^2$, extend the sum (by positivity) to all $a \bmod q$, where $E_{i, q, a}(\beta) = \frac{1}{\varphi(L_q)}\sum_{\chi \neq \chi_0} \Sigma_a(\chi)\psi_{w_i, U}(\chi, \beta)$ with $\Sigma_a(\chi) = \sum_c e(a c/q)\overline{\chi}(c)$. Orthogonality in $a$ gives $\sum_{a \bmod q} |E_{i, q, a}|^2 = \frac{q}{\varphi(L_q)^2}\sum_{b \bmod q} \bigl|\sum_{c \equiv b \,(q)} \sum_{\chi \neq \chi_0}\overline{\chi}(c)\psi_{w_i, U}(\chi, \beta)\bigr|^2$, where $c$ runs over reduced classes modulo $L_q$ with $c \equiv a_1 \pmod{q_1}$. Since $L_q = \lcm(q, q_1)$, for each $b$ there is at most one such $c$, so by Parseval on $(\Z/L_q\Z)^\times$ the right-hand side is $\le \frac{q}{\varphi(L_q)}\sum_{\chi}|\psi_{w_i, U}(\chi, \beta)|^2 \le q \max_\chi |\psi_{w_i, U}(\chi, \beta)|^2$. On $\MM_*$ this gives $\sum_a |E_{i, q, a}(\beta)|^2 \ll q N (\log N)^8$ (using the first regime when $\theta < 1$, and the second, which costs $(\log N)^2$ more, when $\theta = 1$), while on $\mm_*$ ($|\beta| \le \frac{1}{q M}$ with $M = N^{\theta - 1/2}$) the non-principal error is bounded by $\sqrt{M N}(\log N)^3 + \frac{U(\log N)^2}{\sqrt{M}} \ll U N^{-\frac{1}{2}(\theta - 1/2)}(\log N)^3$, proving~(1) and~(2).
\end{proof}

\begin{proof}[Proof of Theorem~\ref{thm:short-gl}]
Set $q_1 = 1$, $\delta = 0$, $S_i := S_{w_i, 1, 1}$, and $L := \lfloor \log_2(U / (4K)) \rfloor$. Taking $Q_1' := N^{\frac{1}{2}(\theta - 1/2) - \varepsilon}$ in Lemma~\ref{lem:coset-arcs} gives $\sup_{\mm_*}|S_1| \ll_\varepsilon U^{1 - \frac{2\theta - 1}{4\theta} + \varepsilon}$, and hence $\int_{\mm_*} |S_1 S_2|^2 \ll_\varepsilon U^{3 - \frac{2\theta - 1}{2\theta} + 3\varepsilon}$. Choose $\lambda \in (0, 1)$ and $\eta > 0$ with $\meas\{|G| > \lambda L\} \ll 2^{-\eta L}$ and $1 - \eta \le 0.98\frac{2\theta - 1}{2\theta} < \frac{2\theta - 1}{2\theta}$: either via Lemma~\ref{lem:lacunary}, with $H_2(c_0(1 - \lambda)) = 0.98\frac{2\theta - 1}{2\theta}$ and $\eta = \eta(\lambda)$, or via Lemma~\ref{lem:transfer} with $\lambda = \lambda(\theta)$ from Table~\ref{tab:lambda} and $\eta = E(\lambda)$. Partition $\T = \MM_* \sqcup \mm_1 \sqcup \mm_2$ with $\mm_1 := \{\alpha \in \mm_* : |G(\alpha)| \le \lambda L\}$ and $\mm_2 := \mm_* \setminus \mm_1$:
\begin{enumerate}
  \item \emph{Slice 1 ($\MM_*$)}: By Lemma~\ref{lem:coset-arcs}(1), the $\MM_*$ error integral is bounded by $O\bigl(L^K Q_1' N^{1/2}(\log N)^{10}\bigr) + O\bigl(L^K (Q_1')^2 N U^{-1}(\log N)^{10}\bigr) = o(U L^K)$. Pointwise for every even $m \le 2N$, the singular-series tail $|\SSg(m) - \SSg_{Q_1'}(m)|$ is at most $\sum_{q > Q_1'} \frac{\mu^2(q)}{\varphi(q)^2}\gcd(q, m)$, which is $\ll_\varepsilon N^\varepsilon (Q_1')^{-1/2} = o(1)$. Since $\SSg(2N - h) \ge 2 C_2$ for every even $h = \sum_{j=1}^K 2^{\nu_j} \le \frac{1}{4}U$, we obtain
  \[
    \int_{\MM_*} S_1(\alpha)\, S_2(\alpha)\, G(\alpha)^K e(-2N\alpha)\,d\alpha \;\ge\; (2 C_2 - o(1))\, U L^K.
  \]
  \item \emph{Slice 3 ($\mm_2$)}: By Cauchy--Schwarz and the choice of $(\lambda, \eta)$,
  \[
    \begin{aligned}
      \int_{\mm_2} |S_1 S_2| \, |G|^K \, d\alpha
      &\;\le\; L^K \bigl(\meas(\mm_2)\bigr)^{1/2} \Bigl(\int_{\mm_*} |S_1 S_2|^2\Bigr)^{1/2} \\
      &\;\ll_\varepsilon\; U L^K \cdot U^{\frac{1}{2}\left(1 - \eta - \frac{2\theta - 1}{2\theta}\right) + 2\varepsilon} \;=\; o(U L^K).
    \end{aligned}
  \]
  \item \emph{Slice 2 ($\mm_1$)}: Pulling out $(\lambda L)^{K - 2}$, we bound $\int_\T |S_i|^2 |G|^2 = \sum_{\nu_1, \nu_2} \sum_{p_1 - p_2 = 2^{\nu_1} - 2^{\nu_2}} (\log p_1)(\log p_2) w_i(\frac{p_1 - N}{U}) w_i(\frac{p_2 - N}{U})$. The diagonal $\nu_1 = \nu_2$ gives $(\|w_i\|_2^2 \frac{\log 2}{\theta} + o(1)) U L^2$; for $\nu_1 \neq \nu_2$ and $h := 2^{\nu_1} - 2^{\nu_2}$, the upper-bound linear sieve applied to the weighted sequence $\{p + h\}$ ($p$ prime, $|p - N| \le U$), with level $D = N^{\theta - 1/2}(\log N)^{-B}$ supplied by GRH (the remainder is $\ll D N^{1/2}(\log N)^2 = U(\log N)^{2 - B}$), and with $w_i(x)w_i(x + h/U)$ bounded in mean by $\|w_i\|_2^2$ via Cauchy--Schwarz, gives $\sum_{p_1 - p_2 = h} \le (2 + o(1))\,\SSg(h)\, \|w_i\|_2^2\, U \frac{(\log N)^2}{\log N \cdot \log D} = \bigl(\frac{4}{2\theta - 1} + o(1)\bigr)\SSg(h)\|w_i\|_2^2 U$. With~\eqref{eq:mersenne} the off-diagonal terms contribute at most $(\frac{4 \cdot 2.60}{2\theta - 1} + o(1))\|w_i\|_2^2 U L^2$.
\end{enumerate}
Since $\|w_1\|_2 \|w_2\|_2 \le 1.40$, taking for $K(\theta)$ the least integer with $K(\theta) > 2 + \log\bigl(\frac{1.40(\frac{\log 2}{\theta} + \frac{10.4}{2\theta - 1})}{2 C_2}\bigr) / (-\log\lambda)$ (giving the two rows of the table in Theorem~\ref{thm:short-gl}) yields net count $\ge c(\theta) U L^K > 0$, with all constants effectively computable via~\cite{Alpoge2026}.
\end{proof}

\begin{proof}[Proof of Theorem~\ref{thm:prog-gl}]
Recall $\Delta = \theta - \frac{1}{2} - \delta > 0$ and $\kappa_Q = \frac{\Delta}{3}$. Since $\delta \le \frac{1}{4}(\theta - \frac{1}{2})$, we have $2\kappa_Q - \frac{\delta}{2} = \frac{2}{3}(\theta - \frac{1}{2}) - \frac{7}{6}\delta > 0$, so by Lemma~\ref{lem:transfer} we may fix $\lambda = \lambda(\theta, \delta) \in (0, 1)$ and $\eta = E(\lambda)$ with $\meas\{|G| \ge \lambda L\} \ll 2^{-\eta L}$ and $1 - \eta < \frac{2\kappa_Q - \delta/2}{\theta}$ (Table~\ref{tab:lambda-prog} gives examples). Moreover, $\delta \le \frac{1}{4}(\theta - \frac{1}{2})$ is equivalent to $\delta + \kappa_Q \le \frac{1}{2}(\theta - \frac{1}{2})$, which gives $U N^{-\frac{1}{2}(\theta - 1/2)} \le \frac{U}{q_0} N^{-\kappa_Q}$, so Lemma~\ref{lem:coset-arcs}(2) simplifies to $\sup_{\mm_*} |S_{w_i, q_1, a_i}| \ll_\varepsilon \frac{U}{\varphi(q_1)} N^{-\kappa_Q + \varepsilon}$ for $q_1 \in \{1, q_0\}$.

(1) Put $S_1 := S_{w_1, q_0, a_1}$, $S_2 := S_{w_2, 1, 1}$, and $L := \lfloor \log_2(U / (4 K_1)) \rfloor = \theta \log_2 N - O(\log\log N)$. Decompose $\T = \MM_* \sqcup \mm_1 \sqcup \mm_2$ with $\MM_*$ at modulus $q_0$:
\begin{itemize}
  \item \emph{Slice~1 ($\MM_*$)}: Multiplying~\eqref{eq:maj-approx} for $S_1$ by the $q_1 = 1$ major-arc approximation $\frac{\mu(d r)}{\varphi(d r)} U \widehat{w_2}(-\beta U) e(N\beta)$ for $S_2$ and summing over $\gcd(a, d r) = 1$ yields $0$ when $\ell \mid (2N - h - a_1)$ and $\ge \frac{2 C_2 - o(1)}{\varphi(q_0)} U$ whenever $\ell \nmid (2N - h - a_1)$ (using pointwise tail decay $\ll_\varepsilon N^\varepsilon Q_1^{-1/2}$). Since $\ell \ge 3$ is odd, $2^1 \not\equiv 2^2 \pmod\ell$, so for every $(\nu_1, \dots, \nu_{K_1 - 1})$ at least $\lfloor L / 2 \rfloor \ge \frac{1}{3}L$ choices of $\nu_{K_1} \in [1, L]$ satisfy $\ell \nmid (2N - h - a_1)$. Thus the $\MM_*$ main term is at least $\frac{(2/3) C_2 - o(1)}{\varphi(q_0)} U L^{K_1}$, while Lemma~\ref{lem:coset-arcs}(1) bounds the $\MM_*$ error integral by $O\bigl(L^{K_1}(Q_1 N^{1/2} + q_0 Q_1^2 N / U)(\log N)^{11}\bigr) = o\bigl(\frac{U L^{K_1}}{\varphi(q_0)}\bigr)$ since $2\delta + 2\kappa_Q + 1 - 2\theta = -\frac{4}{3}\Delta < 0$.
  \item \emph{Slice~3 ($\mm_2$)}: Combining $\sup_{\mm_*}|S_1| \ll_\varepsilon \frac{U}{\varphi(q_0)} N^{-\kappa_Q + \varepsilon}$, $\sup_{\mm_*}|S_2| \ll_\varepsilon U N^{-\kappa_Q + \varepsilon}$, $\int_\T |S_1|^2 \ll \frac{U\log N}{\varphi(q_0)}$, and $\int_\T |S_2|^2 \ll U\log N$ gives
  \[
    \int_{\mm_2} |S_1 S_2| \, |G|^{K_1} \, d\alpha \;\ll_\varepsilon\; L^{K_1} U^{-\frac{\eta}{2}} \frac{U^{3/2}}{\varphi(q_0)^{3/4}} N^{-\kappa_Q + 2\varepsilon} \;=\; o\!\left(\frac{U L^{K_1}}{\varphi(q_0)}\right)
  \]
  by our choice $1 - \eta < \frac{2\kappa_Q - \delta/2}{\theta}$.
  \item \emph{Slice~2 ($\mm_1$)}: Selberg's upper-bound sieve on $p_1 \equiv p_1' \equiv a_1 \pmod{q_0}$ in $[N - U, N + U]$ at GRH level $\vartheta(\theta, \delta) = \frac{\Delta}{\theta} > 0$~\cite[Theorem~3.11]{HR1974} together with~\eqref{eq:mersenne} gives $\int_\T |S_1|^2 |G|^2 \ll_{\theta, \delta} \frac{q_0}{\varphi(q_0)^2} U L^2 \asymp \frac{U L^2}{\varphi(q_0)}$, whereas $\int_\T |S_2|^2 |G|^2 \ll_\theta U L^2$. Hence
  \[
    \int_{\mm_1} |S_1 S_2| \, |G|^{K_1} \, d\alpha \;\le\; C'(\theta, \delta)\, \lambda^{K_1 - 2} \frac{U L^{K_1}}{\varphi(q_0)^{1/2}}.
  \]
\end{itemize}
Choosing $K_1 = \lceil K_0(\theta, \delta) + \frac{\log(2 q_0)}{-2\log\lambda}\rceil$ ensures $C'(\theta, \delta)\lambda^{K_1 - 2} \varphi(q_0)^{1/2} < \frac{1}{3} C_2$, giving a strictly positive net count across all $q_0 = \ell^r \le N^\delta$.

(2) First we establish exact $m$-fold surjectivity $m \cdot \langle 2 \rangle = \Z / q_0\Z$ for $m = \lfloor \log_2 q_0 \rfloor + 1$: represent any $b \in \Z / q_0\Z$ by $b_0 \in \{1, \dots, q_0\}$ ($b_0 = q_0$ when $b \equiv 0$). Since $1 \le b_0 < 2^m$, binary expansion writes $b_0 = \sum_{i = 1}^w 2^{e_i}$ with $1 \le w \le m$; reducing $e_i \bmod s$ to $r_i \in \{1, \dots, s\}$ (via $2^s \equiv 1 \pmod{q_0}$) gives $\sum_{i = 1}^w 2^{r_i} \equiv b \pmod{q_0}$. Because every $2^r$ ($1 \le r \le s$) splits modulo $q_0$ into two summands ($2^r = 2^{r - 1} + 2^{r - 1}$ for $r \ge 2$, and $2^1 \equiv 2^s + 2^s \pmod{q_0}$ for $r = 1$), applying $m - w$ splittings yields $2^{r_1} + \dots + 2^{r_m} \equiv b \pmod{q_0}$.

Now apply Lemma~\ref{lem:coset-arcs} with $\delta_0 := \frac{1}{8}(\theta - \frac{1}{2})$ (valid since $q_0 \le 2^s - 1 = N^{o(1)} \le N^{\delta_0}$ for large $N$), so $\Delta_0 = \frac{7}{8}(\theta - \frac{1}{2})$, $\kappa_Q = \frac{7}{24}(\theta - \frac{1}{2})$, and $(2s)^m \le (2s)^s \le N^{\frac{1}{8}(\theta - 1/2)}$ (using $m \le s$ since $q_0 \le 2^s - 1$). Fix $\lambda = \lambda(\theta) \in (0, 1)$ and $\eta = E(\lambda)$ via Lemma~\ref{lem:transfer} with $1 - \eta \le \frac{3(\theta - 1/2)}{10\theta}$ (Table~\ref{tab:lambda-prog}), set $S_i := S_{w_i, q_0, a_i}$ ($i = 1, 2$), and put $L := \lfloor \log_2(U / (4 K_2)) \rfloor = \theta\log_2 N - O(\log\log N) \ge 3 s$:
\begin{itemize}
  \item \emph{Slice~1 ($\MM_*$)}: For each $h = \sum_{j = 1}^{K_2} 2^{\nu_j}$, summing the product of main terms~\eqref{eq:maj-approx} over $d \mid q_0$ and $\gcd(a, d r) = 1$ gives $\sum_{d \mid q_0} c_d(a_1 + a_2 + h - 2N) = q_0 \mathbf{1}_{h \equiv 2N - a_1 - a_2 (q_0)}$ times the coprime singular series $\ge \frac{2 C_2 - o(1)}{\varphi(q_0)^2} U$. Choosing $(\nu_1, \dots, \nu_{K_2 - m}) \in [1, L]^{K_2 - m}$ freely and representing $2N - a_1 - a_2 - \sum_{j = 1}^{K_2 - m} 2^{\nu_j} \bmod q_0$ via $m$ exponents $r_1, \dots, r_m \in \{1, \dots, s\}$ leaves at least $\lfloor L / s \rfloor^m \ge (2 s)^{-m} L^m$ completions $(\nu_{K_2 - m + 1}, \dots, \nu_{K_2})$. Thus the $\MM_*$ main term is at least $\frac{2 C_2 - o(1)}{\varphi(q_0)^2} q_0 (2 s)^{-m} U L^{K_2}$, whereas the $\MM_*$ error integral is $O\bigl(\frac{q_0}{\varphi(q_0)^2} U L^{K_2} N^{-\frac{2}{3}\Delta_0 + \varepsilon}\bigr) = o\bigl(\frac{q_0}{\varphi(q_0)^2}(2 s)^{-m} U L^{K_2}\bigr)$ since $\frac{2}{3}\Delta_0 = \frac{7}{12}(\theta - \frac{1}{2}) > \frac{1}{8}(\theta - \frac{1}{2})$.
  \item \emph{Slice~3 ($\mm_2$)}: As in part~(1),
  \[
    \int_{\mm_2} |S_1 S_2|\,|G|^{K_2}\,d\alpha \;\ll_\varepsilon\; \frac{q_0}{\varphi(q_0)^2} U L^{K_2} N^{\frac{\theta(1 - \eta)}{2} - \kappa_Q + 2\varepsilon},
  \]
  and $\frac{\theta(1 - \eta)}{2} - \kappa_Q \le (\frac{3}{20} - \frac{7}{24})(\theta - \frac{1}{2}) = -\frac{17}{120}(\theta - \frac{1}{2})$. Since $\frac{17}{120} > \frac{1}{8}$, we have
  \[
    \begin{aligned}
      \int_{\mm_2} |S_1 S_2| \, |G|^{K_2} \, d\alpha
      &\;\ll_\varepsilon\; \frac{q_0}{\varphi(q_0)^2} U L^{K_2} N^{-\frac{17}{120}(\theta - 1/2) + 2\varepsilon} \\
      &\;=\; o\!\left(\frac{q_0}{\varphi(q_0)^2}(2 s)^{-m} U L^{K_2}\right).
    \end{aligned}
  \]
  \item \emph{Slice~2 ($\mm_1$)}: Both $S_1$ and $S_2$ satisfy $\int_\T |S_i|^2 |G|^2 \ll_\theta \frac{q_0}{\varphi(q_0)^2} U L^2$ by~\cite[Theorem~3.11]{HR1974} and~\eqref{eq:mersenne}, yielding
  \[
    \int_{\mm_1} |S_1 S_2| \, |G|^{K_2} \, d\alpha \;\le\; C''(\theta) \lambda^{K_2 - 2} \frac{q_0}{\varphi(q_0)^2} U L^{K_2}.
  \]
\end{itemize}
Taking $K_2 = \lceil K_0'(\theta) + \frac{m\log(2 s)}{-\log\lambda}\rceil$ ensures $C''(\theta)\lambda^{K_2 - 2} < C_2 (2 s)^{-m}$, leaving a strictly positive net representation count for every coprime pair $(a_1, a_2) \pmod{q_0}$.
\end{proof}

\begin{table}[ht]
\centering
\caption{Values of $\lambda$ from Lemma~\ref{lem:transfer} ($m = 14$, $J = 64$) for Theorem~\ref{thm:prog-gl}, and the resulting coefficients $C_1 = \frac{1}{-2\log\lambda}$ of $\log(2 q_0)$ in~(1) \textup{(}with $\delta = \frac{1}{4}(\theta - \frac{1}{2})$\textup{)} and $C_2 = \frac{1}{-\log\lambda}$ of $m\log(2s)$ in~(2).}\label{tab:lambda-prog}
\small
\begin{tabular}{c|ccc|ccc}
\hline
 & \multicolumn{3}{c|}{part (1)} & \multicolumn{3}{c}{part (2)} \\
$\theta$ & required $E >$ & $\lambda$ & $C_1$ & required $E \ge$ & $\lambda$ & $C_2$ \\
\hline
$0.6$ & $0.9375$ & $0.981$ & $26.1$ & $0.9500$ & $0.986$ & $70.9$ \\
$0.7$ & $0.8929$ & $0.961$ & $12.6$ & $0.9143$ & $0.971$ & $34.0$ \\
$0.8$ & $0.8594$ & $0.946$ & $9.0$ & $0.8875$ & $0.959$ & $23.9$ \\
$0.9$ & $0.8333$ & $0.933$ & $7.2$ & $0.8667$ & $0.949$ & $19.1$ \\
$1.0$ & $0.8125$ & $0.922$ & $6.2$ & $0.8500$ & $0.941$ & $16.4$ \\
\hline
\end{tabular}
\end{table}

\section{Proof of Theorem~\ref{thm:hua-gl}}\label{sec:hua}

We use the major arcs of Lemma~\ref{lem:coset-arcs} for the two short-interval prime sums, the explicit formula for the sum over $p_3$, and on the minor arcs a mean value estimate for the sum over $p_3$ which takes the congruence $p_3 \equiv a_3 \pmod{q_0}$ into account.

\begin{lemma}[Hua's inequality in a progression]\label{lem:hua-prog}
Let $k \ge 1$, $q_0 \ge 1$, $a \in \Z$ and $T \ge 1$, and put $f(x) := (2(a + q_0 x))^k$. Then for every $\varepsilon > 0$,
\[
  \int_0^1 \Bigl|\sum_{0 \le x \le T} e\bigl(\alpha f(x)\bigr)\Bigr|^{2^k} d\alpha \;\ll_{k, \varepsilon}\; T^{2^k - k}\, \bigl(q_0 T (|a| + 1)\bigr)^{\varepsilon}.
\]
\end{lemma}

\begin{proof}
This is Hua's inequality for the integer polynomial $f$ of degree $k$. The proof of~\cite[Lemma~2.5]{Vaughan1997} applies verbatim. It proceeds by Weyl differencing and induction on $j \le k$, proving $\int |\sum_x e(\alpha f(x))|^{2^j} \ll T^{2^j - j}(\dots)^\varepsilon$. At step $j$ one counts solutions of $h_1 \cdots h_j\, p_j(x; h) = n$, where (by Taylor expansion) $\Delta_{h_1, \dots, h_j} f = h_1 \cdots h_j\, p_j$ with $p_j$ an integer polynomial of degree $k - j$ in $x$ and leading coefficient $2^k q_0^k \frac{k!}{(k - j)!} \neq 0$. The solutions with $n = 0$ have some $h_i = 0$ or $p_j(x; h) = 0$, and there are $O(T^j)$ of them since each $h$ gives at most $k - j$ roots $x$. For $n \neq 0$ the divisor bound is applied at every step. The only arithmetic input is the divisor bound for nonzero integers of size $\ll (q_0 T(|a| + 1))^{O_k(1)}$, which gives the factor $(q_0 T(|a| + 1))^{\varepsilon}$. Nothing else depends on the coefficients of $f$.
\end{proof}

\begin{proof}[Proof of Theorem~\ref{thm:hua-gl}]
Let $0 \le \delta < \delta_k(\theta)$, put $s := 2^k$, and choose
\[
  \kappa \;:=\; \tfrac{1}{2}\bigl(\tfrac{k - 1}{2}\delta + \kappa^+\bigr), \qquad \kappa^+ := \min\Bigl(\frac{\theta - \frac{1}{2} - \delta}{3},\ 2\Bigl(\frac{\theta}{2k} - \delta\Bigr)\Bigr).
\]
The conditions $\delta < \frac{2(\theta - 1/2)}{3k - 1}$ and $\delta < \frac{2\theta}{k(k + 3)}$ are equivalent to $\frac{k - 1}{2}\delta < \kappa^+$, so
\begin{equation}\label{eq:kappa-cond}
  (k - 1)\delta \;<\; 2\kappa, \qquad \kappa \;<\; \frac{\theta - \frac{1}{2} - \delta}{3}, \qquad \delta + \frac{\kappa}{2} \;<\; \frac{\theta}{2k}.
\end{equation}
By Lemma~\ref{lem:coset-arcs} with $Q_1 := N^\kappa$ (admissible since $q_0 Q_1 \le N^{\delta + \kappa} \le N^{\theta - 1/2}$ and $(q_0 Q_1)^2 \le U(\log N)^{-5}$), and with the arcs $\MM_*$ at modulus $q_1 = q_0$,
\begin{equation}\label{eq:sup-hua}
  \sup_{\mm_*} |S_{w_i, q_0, a_i}| \;\ll_\varepsilon\; U N^{\varepsilon}\Bigl(\frac{N^{-\kappa}}{\varphi(q_0)} + N^{-\frac{1}{2}(\theta - \frac{1}{2})}\Bigr) \;=:\; U N^{\varepsilon} X.
\end{equation}
Define
\[
  P_{k, q_0, a_3}(\alpha) \;:=\; \sum_{\substack{p_3 \le M \\ p_3 \equiv a_3 \pmod{q_0}}} (\log p_3)\, e\bigl((2 p_3)^k \alpha\bigr), \qquad M \;:=\; \frac{1}{2}\!\left(\frac{U}{4}\right)^{1/k}.
\]
Because $(2 p_3)^k \le \frac{1}{4}U$ for every $p_3 \le M$, the same overlap argument as above ensures $w_2\bigl(\frac{p_2 - N}{U}\bigr) = 1$ on every solution $p_1 + p_2 + (2 p_3)^k = 2N$ with $|p_1 - N| \le \frac{1}{2}U$. The expected size of the main term is $\frac{q_0}{\varphi(q_0)^3} U M \asymp \frac{U M}{\varphi(q_0)^2}$.

\smallskip
\noindent\emph{Step~1 (Minor arcs).} Expanding $|P_{k, q_0, a_3}|^{s}$ and using positivity (the weights $\log p_3$ are nonnegative and primes $p_3 \equiv a_3$ form a subset of the integers $a_3 + q_0 x$), Lemma~\ref{lem:hua-prog} with $T := M/q_0$ gives $\int_0^1 |P_{k, q_0, a_3}|^{s} \ll (M/q_0)^{s - k} N^{\varepsilon}$; note $q_0 \le N^\delta \le M^{1/2}$ since $\delta < \frac{\theta}{2k}$. By Parseval, $\int_0^1 |S_{w_i, q_0, a_i}|^2 \ll \frac{U \log N}{\varphi(q_0)}$. Hölder's inequality with exponents $(\frac{2s}{s - 2}, 2, s)$ and $\int_{\mm_*}|S_1|^{2s/(s-2)} \le \sup_{\mm_*}|S_1|^{4/(s - 2)}\int|S_1|^2$ give
\[
  \begin{aligned}
    \int_{\mm_*} |S_{w_1, q_0, a_1} S_{w_2, q_0, a_2} P_{k, q_0, a_3}|\,d\alpha
    &\;\le\; \sup_{\mm_*}|S_{w_1, q_0, a_1}|^{\frac{2}{s}} \Bigl(\frac{U \log N}{\varphi(q_0)}\Bigr)^{1 - \frac{1}{s}} \\
    &\qquad\times \Bigl(\frac{M}{q_0}\Bigr)^{1 - \frac{k}{s}} N^{\varepsilon} \\
    &\;\ll\; \frac{U M}{\varphi(q_0)^2}\, (U M^{-k})^{\frac{1}{s}}\, X^{\frac{2}{s}}\, q_0^{\frac{1 + k}{s}} N^{2\varepsilon}.
  \end{aligned}
\]
Since $U M^{-k} \asymp_k 1$ and $X^2 q_0^{1 + k} \ll N^{(k - 1)\delta - 2\kappa} + N^{(k + 1)\delta - (\theta - \frac{1}{2})}$, both exponents are negative by~\eqref{eq:kappa-cond} and $\delta < \frac{\theta - 1/2}{k + 1}$. Hence the minor arcs contribute $\ll \frac{q_0}{\varphi(q_0)^3} U M N^{-\eta_1}$ with $\eta_1 := \frac{1}{s}\min\bigl(2\kappa - (k - 1)\delta,\ \theta - \frac{1}{2} - (k + 1)\delta\bigr) - 3\varepsilon > 0$.

\smallskip
\noindent\emph{Step~2 (Major arcs).} On $\alpha = \frac{a}{d r} + \beta \in \MM_*$ ($d \mid q_0$, $\gcd(r, q_0) = 1$, $r \le Q_1$, $|\beta| \le \frac{(\log N)^4}{U}$), put $L_{d r} = q_0 r$. Coset character orthogonality modulo $q_0 r$ (as in Lemma~\ref{lem:coset-arcs}, there are $\varphi(r) \le r$ reduced classes $c \bmod q_0 r$ with $c \equiv a_3 \pmod{q_0}$), GRH ($\psi(u, \chi) - \delta_{\chi = \chi_0}u \ll u^{1/2}(\log N)^2$), and Abel summation against $e\bigl((2 u)^k \beta\bigr)$, whose total variation on $[0, M]$ is $1 + 2\pi|\beta|(2M)^k \ll (\log N)^4$, give
\[
  P_{k, q_0, a_3}\!\left(\frac{a}{d r} + \beta\right) \;=\; P^* \;+\; E_P, \qquad E_P \;\ll\; \sqrt{r}\, M^{1/2} (\log N)^6,
\]
\[
  P^* \;:=\; \frac{e\bigl(a\overline{r}(2 a_3)^k / d\bigr)}{\varphi(q_0)\varphi(r)}\, S_k^*(r, a\overline{d}) \int_0^M e\bigl((2 u)^k \beta\bigr)\,du,
\]
where $S_k^*(r, b) := \sum_{\gcd(c, r) = 1} e\bigl(b(2 c)^k / r\bigr)$. Write $S_i = S_i^* + E_i$ with $S_i^*$ the main term of~\eqref{eq:maj-approx}; recall that $S_i^* = 0$ unless $r$ is squarefree, that $|S_i^*| \le \frac{U|\widehat{w_i}(-\beta U)|}{\varphi(q_0)\varphi(r)}$, and that $\sum_{\gcd(a, d r) = 1}|E_i|^2 \ll d r N (\log N)^8$. For squarefree $r$, Weil's bound gives $|S_k^*(r, b)| \le k^{\omega(r)} r^{1/2}$, hence $|P^*| \ll \frac{M r^{\varepsilon}}{\varphi(q_0) r^{1/2}}$; trivially $|P^*| \le \frac{M}{\varphi(q_0)}$ for all $r$. Summing over $d \mid q_0$ (with $\sum_{d \mid q_0} d \ll q_0^{1 + \varepsilon}$), $r \le Q_1$ and $a$, and using Cauchy--Schwarz in $a$ for the $E_i$, the error terms are bounded relative to the main size $\frac{U M}{\varphi(q_0)^2}$ as follows:
\begin{itemize}
  \item $S_1^* S_2^* E_P$: bounded by
  \[
    \frac{q_0^{1 + \varepsilon}}{\varphi(q_0)^2}\, U M^{1/2} Q_1^{1/2} (\log N)^{8}, \quad\text{i.e.\ relative size } N^{\delta + \kappa/2 - \theta/(2k) + 2\varepsilon};
  \]
  \item $E_1 S_2^* P^*$ and $S_1^* E_2 P^*$: bounded by
  \[
    \frac{q_0^{1 + \varepsilon}}{\varphi(q_0)^2} N^{1/2} M Q_1^{1/2} (\log N)^{8}, \quad\text{i.e.\ relative size } N^{\delta + \kappa/2 + 1/2 - \theta + 2\varepsilon};
  \]
  \item $E_1 E_2 P^*$ (trivial bound for $P^*$; the $\beta$-range has length $\ll (\log N)^4/U$): bounded by
  \[
    \frac{q_0^{1 + \varepsilon}}{\varphi(q_0)} \frac{N M Q_1^2}{U}(\log N)^{12}, \quad\text{i.e.\ relative size } N^{2\delta + 2\kappa + 1 - 2\theta + 2\varepsilon};
  \]
  \item the remaining products are smaller: $E_1 S_2^* E_P$ (and $S_1^* E_2 E_P$) has relative size at most that of the first bullet times $N^{\delta + \kappa + 1/2 - \theta + \varepsilon}$, and $E_1 E_2 E_P$ at most that of the third bullet times $N^{\delta + \kappa/2 - \theta/(2k) + \varepsilon}$.
\end{itemize}
By~\eqref{eq:kappa-cond} all three exponents are negative: the first by the third condition; the second and third because $\kappa < \frac{1}{3}(\theta - \frac{1}{2} - \delta)$ and $\delta < \theta - \frac{1}{2}$ give $\delta + \frac{\kappa}{2} < \frac{1}{6}(5\delta + \theta - \frac{1}{2}) < \theta - \frac{1}{2}$ and $2\delta + 2\kappa < \frac{2}{3}(2\delta + \theta - \frac{1}{2}) < 2\theta - 1$. Hence the major-arc errors are $\ll \frac{q_0}{\varphi(q_0)^3} U M N^{-\eta_2}$ for some $\eta_2 = \eta_2(\theta, k, \delta) > 0$.

On the main term, for every $u \in [0, M]$ we have $0 \le (2u)^k \le \frac{1}{4}U$, so Fourier inversion gives the identity below; since $|\widehat{w_i}(t)| \ll \exp(-c|t|^{1/2})$, extending the $\beta$-integral from $|\beta| \le (\log N)^4/U$ to $\R$ costs only $\ll \frac{q_0}{\varphi(q_0)^3} U M \exp(-c(\log N)^2)$, which is smaller than any power of $N$:
\[
  \begin{aligned}
    U^2 \int_\R \widehat{w_1}(-\beta U)\, \widehat{w_2}(-\beta U)\, e\bigl((2 u)^k \beta\bigr)\, d\beta
    &\;=\; U \int_\R w_1(v)\, w_2\!\left(-v - \frac{(2 u)^k}{U}\right) dv \\
    &\;=\; U.
  \end{aligned}
\]
Writing $a = r a_d + d a_r$, the congruence $a_1 + a_2 + (2 a_3)^k \equiv 2N \pmod{q_0}$ makes the $d$-phase identically $1$, so $\sum_{d \mid q_0} \varphi(d) = q_0$. Over $r$ coprime to $q_0$, the factor $\mu(r)^2$ from $S_1 S_2$ restricts $r$ to squarefree integers, where $\frac{1}{\varphi(r)^3}\bigl|\sum_{\gcd(a, r)=1} S_k^*(r, a) e(-2N a / r)\bigr| \ll_{k, \varepsilon} r^{-2 + \varepsilon}$. Hence the singular-series tail beyond $Q_1$ is $O_{k, \varepsilon}(Q_1^{-1 + \varepsilon}) = O_{k, \varepsilon}(N^{-\kappa + \varepsilon})$, and the completed singular series factors into
\[
  \SSg_{k, q_0}(2N) \;=\; \prod_{\ell \nmid q_0} \left(1 + \frac{\ell\, \nu_k^*(\ell; 2N) - (\ell - 1)}{(\ell - 1)^3}\right),
\]
where $\nu_k^*(\ell; 2N) := \#\{1 \le c \le \ell - 1 : (2 c)^k \equiv 2N \pmod\ell\}$. At $\ell = 2$ ($2 \nmid q_0$), $2N$ is even and $(2 \cdot 1)^k \equiv 0 \pmod 2$, so $\nu_k^*(2; 2N) = 1$ and the local factor equals $2$. At every odd prime $\ell \ge 3$, $\nu_k^*(\ell; 2N) \ge 0$ implies $1 + \frac{\ell \nu_k^*(\ell; 2N) - (\ell - 1)}{(\ell - 1)^3} \ge 1 - \frac{1}{(\ell - 1)^2}$. Thus $\SSg_{k, q_0}(2N) \ge 2 \prod_{\ell \ge 3}\bigl(1 - \frac{1}{(\ell - 1)^2}\bigr) = 2 C_2$. Taking $\eta := \min(\eta_1, \eta_2, \kappa/2)$ completes the proof of~\eqref{eq:hua-asymp}.
\end{proof}

\begin{remark}
For comparison, the natural limit of the method is $\delta < \min(\theta - \frac{1}{2}, \frac{\theta}{2k})$: under GRH the primes $p_1, p_2$ in intervals of length $N^\theta$ are equidistributed modulo $q_0$ only for $q_0 \le N^{\theta - 1/2 - \varepsilon}$, and the primes $p_3 \le M$ only for $q_0 \le M^{1/2 - \varepsilon}$. The value $\delta_k(\theta)$ is a positive proportion of this limit: for $\theta = 1$ the ratio is $\frac{2}{3}$ for $k = 2$ and $\frac{4}{k + 3}$ for $k \ge 3$ (for example $\delta_2(1) = \frac{1}{6}$ against $\frac{1}{4}$, and $\delta_3(1) = \frac{1}{9}$ against $\frac{1}{6}$), while as $\theta \to \frac{1}{2}$ it tends to $\frac{1}{k + 1}$.
\end{remark}

\section{An unconditional version of Theorem~\ref{thm:hua-gl}}\label{sec:unconditional}

In this section we do not assume GRH. The point is that the minor arcs in Theorem~\ref{thm:hua-gl} only require a pointwise bound for the sum over the small prime $p_3$, while the two short-interval prime sums enter through their $L^2$ norms. Hence a logarithmic saving on the minor arcs suffices, and the major arcs can be restricted to the Siegel--Walfisz range.

\begin{theorem}[Unconditional binary Hua--Goldbach problem with almost equal primes]\label{thm:hua-unc}
Let $k \ge 2$, $\frac{7}{12} < \theta \le 1$ and $A > 0$. Put $U := N^\theta$, $M := \frac{1}{2}(\frac{1}{4}U)^{1/k}$, and let $w_1 \in C_c^\infty([-\frac{1}{2}, \frac{1}{2}])$, $w_2 \in C_c^\infty([-1, 1])$ be the fixed weights of Section~\ref{sec:proofs} \textup{(}$\int w_1 = 1$, $w_2 \equiv 1$ on $[-\frac{3}{4}, \frac{3}{4}]$\textup{)}. Then, for every even integer $2N$,
\begin{multline*}
  R_{k, \theta}(2N) \;:=\; \sum_{\substack{p_1 + p_2 + (2 p_3)^k = 2N \\ p_3 \le M}} (\log p_1)(\log p_2)(\log p_3) \\
  \times w_1\!\left(\frac{p_1 - N}{U}\right) w_2\!\left(\frac{p_2 - N}{U}\right) \\
  =\; \SSg_k(2N)\, U M \;+\; O_{k, \theta, A}\!\left(\frac{U M}{(\log N)^A}\right),
\end{multline*}
where $\SSg_k(2N) := \SSg_{k, 1}(2N) \ge 2 C_2$ is the singular series of Theorem~\ref{thm:hua-gl} with $q_0 = 1$. The implied constant depends also on $w_1, w_2$ and is not effective. In particular, every even integer $2N \ge N_0(k, \theta)$, with $N_0$ ineffective, has $\gg_{k, \theta} N^{\theta(1 + 1/k)}(\log N)^{-3}$ representations $2N = p_1 + p_2 + (2 p_3)^k$ with $|p_1 - N|, |p_2 - N| \le N^\theta$ and $p_3 \le \frac{1}{2}(\frac{1}{4}N^\theta)^{1/k}$.
\end{theorem}

We use two classical inputs.

\begin{lemma}[Primes in short intervals and progressions to small moduli]\label{lem:short-ap-unc}
Let $\frac{7}{12} < \theta \le 1$ and $A, B > 0$. Uniformly for $x \asymp N$, $N^\theta (\log N)^{-A - B - 2} \le y \le 2N^\theta$, $q \le (\log N)^B$ and $(c, q) = 1$,
\[
  \sum_{\substack{x < p \le x + y \\ p \equiv c \pmod q}} \log p \;=\; \frac{y}{\varphi(q)} \;+\; O_{A, B, \theta}\bigl(y (\log N)^{-A}\bigr).
\]
\end{lemma}

\begin{proof}
For $q = 1$ this is the prime number theorem in short intervals in Huxley's range~\cite{Huxley1972}. For $q \le (\log N)^B$ it follows in the standard way from the explicit formula together with three inputs: Huxley's zero-density estimate $\sum_{\chi \bmod q} N(\sigma, T, \chi) \ll (qT)^{12(1 - \sigma)/5}(\log qT)^{c}$~\cite{Huxley1975}; the Vinogradov--Korobov zero-free region for $L(s, \chi)$, $\chi \bmod q$, $q \le (\log N)^B$ (needed to save an arbitrary power of $\log N$); and Siegel's theorem for a possible exceptional zero. In fact a stronger statement, with an average over moduli $q \le y/x^{11/20 + \varepsilon}$ and every $x$, is due to Perelli, Pintz and Salerno~\cite{PPS1984,PPS1985} and Timofeev~\cite{Timofeev1987} (see also~\cite[eq.~(1.1)]{Koukoulopoulos2014}); it implies the lemma for each individual $q \le (\log N)^B$, since the main term is $\gg y(\log N)^{-B}$.
\end{proof}

\begin{lemma}[Hua]\label{lem:hua-minor}
Let $k \ge 1$ and $A > 0$. There is $\sigma = \sigma(k, A) > 0$ such that the following holds. If $\alpha = \frac{a}{q} + \beta$ with $(a, q) = 1$, $|\beta| \le q^{-2}$ and $(\log M)^\sigma \le q \le M^k (\log M)^{-\sigma}$, then
\[
  \sum_{p \le M} (\log p)\, e(\alpha p^k) \;\ll_{k, A}\; M (\log M)^{-A}.
\]
\end{lemma}

\begin{proof}
Without the weight $\log p$ this is Hua's theorem~\cite[Theorem~10]{Hua1965} (the classical log-power saving for Weyl sums over primes in the range $(\log M)^\sigma \le q \le M^k(\log M)^{-\sigma}$, proved by Vinogradov's method). The weight is removed by partial summation, which uses the unweighted bound for all $t \in [M(\log M)^{-A - 1}, M]$; this only increases $\sigma$ by $O(k(A + 1))$, which is harmless since $\sigma = \sigma(k, A)$ is at our disposal. \textup{(}We use the lemma only with $C = 1$.\textup{)}
\end{proof}

\begin{proof}[Proof of Theorem~\ref{thm:hua-unc}]
Write $L := \log N$ and let $B_1 = B_1(k, A) > 0$ be large. Put $Q_0 := L^{B_1}$ and $Q := U L^{-B_1}$. For $i = 1, 2$ let $S_i(\alpha) := \sum_p (\log p) w_i(\frac{p - N}{U}) e(p\alpha)$, and let $P(\alpha) := \sum_{p \le M} (\log p) e((2p)^k \alpha)$, so that $R_{k, \theta}(2N) = \int_0^1 S_1 S_2 P\, e(-2N\alpha)\,d\alpha$.

\emph{Dissection.} By Dirichlet's theorem every $\alpha$ has a representation $\alpha = \frac{a}{q} + \beta$ with $(a, q) = 1$, $q \le Q$ and $|\beta| \le \frac{1}{qQ}$. Let $\MM$ be the set of $\alpha$ with such a representation with $q \le Q_0$; then $|\beta| \le \frac{L^{B_1}}{qU}$ on $\MM$. The arcs are pairwise disjoint for large $N$ (it suffices that $Q > 2Q_0$), and $\meas(\MM) \le \sum_{q \le Q_0} \varphi(q)\frac{2}{qQ} \le \frac{2Q_0}{Q} = \frac{2L^{2B_1}}{U}$. Let $\mm := [0, 1) \setminus \MM$.

\emph{Minor arcs.} Let $\alpha \in \mm$ and apply Dirichlet's theorem to $\alpha' := 2^k\alpha$ with the same parameter $Q$: $\alpha' = \frac{b}{r} + \gamma$ with $(b, r) = 1$, $r \le Q$ and $|\gamma| \le \frac{1}{rQ} \le r^{-2}$. Then $\alpha = \frac{b + jr}{2^k r} + \frac{\gamma}{2^k}$ for some integer $j$; if the reduced denominator $q''$ of $\frac{b + jr}{2^k r}$ satisfied $q'' \le Q_0$, then, since $q'' \le 2^k r$ and $|\gamma/2^k| \le \frac{1}{2^k r Q} \le \frac{1}{q'' Q}$, we would have $\alpha \in \MM$. Hence $r > 2^{-k}Q_0$. Since $M^k = 2^{-k-2}U$, we get $(\log M)^\sigma \le 2^{-k}Q_0 < r \le Q \le M^k(\log M)^{-\sigma}$ once $B_1 > \sigma + 1$, where $\sigma := \sigma(k, A + 2)$ from Lemma~\ref{lem:hua-minor}. That lemma, applied to $\alpha'$, gives $\sup_{\mm}|P| \ll M L^{-A - 2}$. By Cauchy--Schwarz and Parseval, $\int_0^1 |S_i|^2 \ll U L$, so
\begin{multline*}
  \Bigl|\int_\mm S_1 S_2 P\, e(-2N\alpha)\,d\alpha\Bigr| \;\le\; \sup_\mm |P| \Bigl(\int_0^1 |S_1|^2\Bigr)^{1/2}\Bigl(\int_0^1 |S_2|^2\Bigr)^{1/2} \\
  \ll\; U M L^{-A - 1}.
\end{multline*}

\emph{Major arcs: approximations.} Let $\alpha = \frac{a}{q} + \beta \in \MM$. Grouping the primes $p \nmid q$ by residue classes $c \bmod q$ (primes $p \mid q$ contribute $\ll L^2$) and applying partial summation to $t \mapsto w_i(\frac{t - N}{U}) e(t\beta)$, whose total variation is $\ll 1 + |\beta| U \ll L^{B_1}/q$, Lemma~\ref{lem:short-ap-unc} (with $B = B_1$ and $A$ replaced by $A + 3B_1 + 3$; subintervals shorter than $U L^{-A - 3B_1 - 4}$ are estimated trivially) gives, after summing over the $\varphi(q) \le q$ classes,
\[
  S_i(\alpha) \;=\; \frac{\mu(q)}{\varphi(q)}\, U\, \widehat{w_i}(-\beta U)\, e(N\beta) \;+\; O\bigl(U L^{-A - 2B_1 - 2}\bigr),
\]
because $\sum_{c \bmod q,\, (c, q) = 1} e(ac/q) = \mu(q)$ and $\int w_i(\frac{t - N}{U}) e(t\beta)\,dt = U \widehat{w_i}(-\beta U) e(N\beta)$. Similarly, the Siegel--Walfisz theorem and partial summation (the total variation of $u \mapsto e((2u)^k\beta)$ on $[0, M]$ is $\ll 1 + |\beta| (2M)^k \ll L^{B_1}/q$) give
\[
  P(\alpha) \;=\; \frac{S_k^*(q, a)}{\varphi(q)} \int_0^M e\bigl((2u)^k \beta\bigr)\,du \;+\; O\bigl(M L^{-A - 2B_1 - 2}\bigr),
\]
where $S_k^*(q, a) := \sum_{c \bmod q,\, (c, q) = 1} e(a(2c)^k/q)$.
Denote the main terms by $S_i^*$, $P^*$. Since $|S_i|, |S_i^*| \ll U L$ and $|P|, |P^*| \ll M L$, replacing $S_1 S_2 P$ by $S_1^* S_2^* P^*$ on $\MM$ costs $\ll \meas(\MM)\cdot U^2 M L^{2 - A - 2B_1 - 2} \ll U M L^{-A}$.

\emph{Major arcs: main term.} We have
\begin{multline*}
  \int_\MM S_1^* S_2^* P^* e(-2N\alpha)\,d\alpha \;=\; \sum_{q \le Q_0} \frac{\mu(q)^2}{\varphi(q)^3} \sum_{\substack{a \bmod q \\ (a, q) = 1}} S_k^*(q, a)\, e\!\left(-\frac{2N a}{q}\right) \\
  \times \int_{|\beta| \le \frac{L^{B_1}}{qU}} U^2 \widehat{w_1}(-\beta U)\widehat{w_2}(-\beta U) \int_0^M e\bigl((2u)^k\beta\bigr)\,du\,d\beta.
\end{multline*}
Extending the $\beta$-integral to $\R$ costs $\ll U M (q L^{-B_1})^3$ by the rapid decay of $\widehat{w_i}$, and the extended integral equals $U M$ exactly, as in the proof of Theorem~\ref{thm:hua-gl} (Step~2): for each $u \in [0, M]$ one has $(2u)^k \le \frac{1}{4} U$, so $U^2 \int_\R \widehat{w_1}(-\beta U)\widehat{w_2}(-\beta U) e((2u)^k \beta)\,d\beta = U \int_\R w_1(v) w_2(-v - (2u)^k/U)\,dv = U$. For squarefree $q$ the arithmetic factor $A_q := \frac{1}{\varphi(q)^3}\sum_{a} S_k^*(q, a) e(-2Na/q)$ is multiplicative with $A_\ell = \frac{\ell \nu_k^*(\ell; 2N) - (\ell - 1)}{(\ell - 1)^3}$. For odd $\ell$ one has $\nu_k^* \le k$ if $\ell \nmid 2N$ and $\nu_k^* = 0$ if $\ell \mid 2N$, so $|A_\ell| \ll k\ell^{-2}$, while $A_2 = 1$; hence $|A_q| \le (Ck)^{\omega(q)} q^{-2} \ll_{k, \varepsilon} q^{-2 + \varepsilon}$. Hence the errors from extending the $\beta$-integral and from completing the singular series are $\ll U M (L^{-3B_1}\sum_{q \le Q_0} q^{1 + \varepsilon} + \sum_{q > Q_0} q^{-2 + \varepsilon}) \ll U M L^{-B_1/2}$, and the main term is $\SSg_k(2N) U M$ with $\SSg_k(2N) = \sum_{q \ge 1} \mu(q)^2 A_q = \prod_\ell (1 + A_\ell) \ge 2 C_2$ as in Section~\ref{sec:hua}. Choosing $B_1 \ge 2A + 2\sigma + 2$ completes the proof.
\end{proof}

\begin{remark}
The exponent $\frac{7}{12}$ comes only from Lemma~\ref{lem:short-ap-unc}. Any improvement of the zero-density estimate for Dirichlet $L$-functions to moduli $q \le (\log N)^B$, such as an extension of the Guth--Maynard estimate~\cite{GuthMaynard2024} with polynomial dependence on $q$, would lower it accordingly; with the exponent $\frac{30}{13}$ one would obtain $\theta > \frac{17}{30}$. Under GRH, Theorem~\ref{thm:hua-gl} gives the full range $\theta > \frac{1}{2}$ and also allows progressions to moduli $q_0 \le N^{\delta_k(\theta)}$.
\end{remark}

\section*{Declarations}

\noindent\textbf{Funding.}
No external funding was received for conducting this study.

\medskip\noindent\textbf{Competing interests.}
The author declares no competing financial or non-financial interests.

\medskip\noindent\textbf{Data and code availability.}
The numerical constants (the table in Theorem~\ref{thm:short-gl}, Table~\ref{tab:lambda} and~\eqref{eq:mersenne}) were computed with short scripts that are available from the author on request.

\section*{AI Declaration}

The author chose the research questions and the overall ideas. Generative AI (Google Gemini) was used, under the author's direction, to develop the arguments, check the validity of the proofs and computations, and draft the manuscript. The author takes full responsibility for the content.

\end{document}